\documentclass[pdflatex,sn-mathphys,Numbered]{sn-jnl}

\usepackage[T1]{fontenc}%
\usepackage{amsmath,amssymb,amsfonts}%
\usepackage{amsthm}%
\usepackage{xcolor}%
\usepackage{textcomp}%
\usepackage{manyfoot}%
\usepackage{booktabs}%

\theoremstyle{plain}
\newtheorem{theorem}{Theorem}[section]
\newtheorem{lemma}[theorem]{Lemma}
\newtheorem{proposition}[theorem]{Proposition}
\newtheorem{corollary}[theorem]{Corollary}
\theoremstyle{definition}
\newtheorem{definition}[theorem]{Definition}
\newtheorem{question}[theorem]{Question}
\theoremstyle{remark}
\newtheorem{remark}[theorem]{Remark}

\newcommand{\F}{\mathcal{F}}
\newcommand{\G}{\mathcal{G}}
\newcommand{\C}{\mathcal{C}}
\newcommand{\M}{\mathcal{M}}
\newcommand{\N}{\mathcal{N}}
\newcommand{\T}{\mathcal{T}}
\newcommand{\B}{\mathcal{B}}
\newcommand{\p}{\mathbb{P}}

\newcommand{\bn}{[n]}

\allowdisplaybreaks
\begin{document}

\title[Maximal antichains of small LYM weight]{Maximal antichains of small LYM weight}

\author*[1,2]{\fnm{Paul} \sur{Horn}}\email{paul.horn@du.edu}

\author[3]{\fnm{Adam} \sur{Paprzycki}}\email{adam.paprzycki.113@gmail.com}

\author[4]{\fnm{Sebastian L.} \sur{Walsh}}\email{hihihiha2023@163.com}

\affil*[1]{\orgdiv{Department of Mathematics}, \orgname{University of Denver},
  \orgaddress{\city{Denver}, \state{CO}, \country{USA}}}

\affil[2]{\orgdiv{Department of Mathematics and Applied Mathematics}, \orgname{University of Johannesburg},
  \orgaddress{\city{Johannesburg},  \country{South Africa}}}

\affil[3]{\orgname{XIV Liceum Og\'olnokszta\l{}c\k{a}ce im.\ Stanis\l{}awa Staszica},
  \orgaddress{\city{Warsaw}, \country{Poland}}}

\affil[4]{\orgname{Home-schooled student}, \orgaddress{\city{Shanghai}, \country{China}}}

\abstract{
The classical Sperner's Theorem and LYM inequality give sharp upper bounds for the size of the largest antichain in the Boolean lattice.  The LYM inequality, in particular, gives a natural weight function $L$ on set systems $L(\mathcal{F}) = \sum_{Y \in \mathcal{F}} {n \choose |Y|}^{-1}$ and shows that $L(\mathcal{F}) \leq 1$ for any antichain.  In this paper, we study the reverse of this question: how small can $L(\mathcal{F})$ be for a \emph{maximal} antichain?  Our main result is that if $\F$ is a maximal antichain, then $L(\F) \geq (\sqrt{2})^{-n}$ while there exist maximal antichains with $L(\F) \leq (4/5)^{n+o(n)}$.   We show that our lower bound is actually tight for `weakly saturated' families of sets; that is families so that every set not in the family is comparable to some element of the family.  In addition, we study the problem for restricted classes of antichains showing that, for instance, there are exponentially small (in terms of $L(\mathcal{F})$) antichains that lie entirely on or below the middle level of the Boolean lattice.
}



\maketitle

\section{Introduction}

\subsection{Background}

Sperner's theorem~\cite{Sperner} is a foundational result in the theory of partially ordered sets and extremal set theory.  It answers a natural question -- what is the largest antichain in the Boolean lattice, or equivalently what is the largest family of subsets of $[n]$ with the property that no member is a subset of another member.  A natural construction of such a family is to take all subsets of a given size.  Such a construction is largest if all sets are of size $\lfloor n/2 \rfloor.$   Sperner's theorem proves that this indeed gives the best construction -- that is, that any antichain in the Boolean lattice has size at most ${n \choose \lfloor n/2 \rfloor}$.  Since its discovery, Sperner's theorem has led to a tremendous amount of additional research, with many generalizations and strengthenings.

One notable strengthening is the LYM Inequality.  The LYM inequality~\cite{Lubell,Yamamoto,Meshalkin,Bollobas} says that if $\mathcal{F} \subseteq 2^{[n]}$ is an antichain, then
\begin{equation}\label{eq:lym}
  L(\F):=\sum_{A\in\F}\frac{1}{\binom{n}{|A|}}\le1 .
\end{equation}
We call $L(\F)$ the \emph{LYM weight} of $\F$; in the literature it is also called the
\emph{BLYM value} or the \emph{Lubell function} of $\F$.  The LYM inequality immediately implies Sperner's theorem, now in a stronger form taking into account the size of the elements of $\F$.  In this sense, it formalizes the obvious notion that it is more difficult for small (or large) sets to be in large antichains because they are contained in (or contain) many more sets which can no longer be in the antichain.

In this paper, we investigate a complementary problem: how \emph{small} can an antichain of the Boolean lattice be?  To make this problem interesting and well-defined, we must avoid some natural problems.  First, of course even the empty set is technically an antichain, and even if we insist on the antichain being non-empty a single element family is an antichain.  It hence is more natural to look at \emph{maximal} antichains.   Even this is not sufficient to make the problem interesting however, as $\F = \{ \emptyset \}$ or $\F = \{[n]\}$ are both one element maximal antichains.  Note that, however, for both of these examples $L(\mathcal{F}) = 1$.  This raises, then, the following question.

\begin{question}\label{q:main}
How small can $L(\F)$ be for a maximal antichain $\F\subseteq2^{\bn}$?
\end{question}

Note that it is easy to see that this value is less than one; indeed, it tends to zero with $n$.  A first example would be $\mathcal{F} = \{\{1\}, [n] \setminus \{1\}\},$ for which $L(\mathcal{F}) = \frac{2}{n}$.  Even this turns out to be far from the truth.  While we are unable to resolve Question \ref{q:main} in its entirety, we are able to derive upper and lower bounds showing that this number is actually exponentially small in $n$:
\begin{theorem}
Let $\mathcal{L}_n$ denote the minimum value of $L(\F)$ over all maximal antichains of $2^{[n]}$.  Then
\[
(1/\sqrt{2})^{\,n+o(n)} \leq \mathcal{L}_n \leq (4/5)^{\,n+o(n)},
\]
where $1/\sqrt{2}=0.7071\ldots$. More precisely, if $4\mid n$, then $\mathcal{L}_n\ge\binom{n/2}{n/4}^{-1}$. \label{thm:main-combined}
\end{theorem}

The proof of Theorem \ref{thm:main-combined} is split into two parts: the construction for the upper bound is analyzed as Theorem  \ref{thm:main-construction}, while the lower bound is proved as Theorem \ref{thm:unrestricted}.

While the two bounds of Theorem~\ref{thm:main-combined} are arguably quite far apart, it is unclear to the authors what the truth should be, and it is an interesting open question to resolve the gap.  There is, however, a fundamental issue with improving the lower bound.  We say that a family $\mathcal{F}$ is \emph{weakly saturated} if it has the property that for every $X \not\in \mathcal{F}$, there exists a $Y \in \mathcal{F}$ so that $X \subseteq Y$ or $Y \subseteq X$.  Every maximal antichain is weakly saturated, but note that we do not assume that a weakly saturated $\mathcal{F}$ is actually antichain -- that is, a weakly saturated family can have comparable elements.  Our lower bound proof applies in the weakly saturated case as well, and in this case it is sharp up to lower order factors.  That is,
\begin{theorem}
Let $\mathcal{W}_n$ denote the minimum value of $L(\F)$ over all weakly saturated families of $2^{[n]}$.  Then
\[
\mathcal{W}_n = (\sqrt{2})^{-n + o(n)}.
\] \label{thm:weak-combined}
\end{theorem}
We prove this as Theorem~\ref{thm:covering}. The construction we give for the upper bound cannot easily be converted to a true antichain, and it seems quite plausible that a true antichain has to be considerably larger with respect to the LYM weight.

A natural additional question is raised by our upper bound of Theorem \ref{thm:main-combined}.  In this construction, a combination of relatively large and relatively small sets are used to make the antichain of small weight.  One might wonder whether `flatter' maximal antichains necessitate larger weight.  Flat maximal antichains, which lie in two consecutive levels, were studied by Gr\"uttm\"uller, Hartmann, Kalinowski, Leck and Roberts \cite{GHKLR09} and by Griggs, Hartmann, Kalinowski, Leck and Roberts \cite{GHKLR21}.  For them, our techniques imply that $L(\mathcal{F}) \geq \frac{1}{n};$ see Remark \ref{rem:flat} below.    Complementing this, we study the case where the antichain must lie on or below the middle level.  Under this weaker hypothesis, we find that there are still exponentially small (with respect to $L(\F)$) maximal antichains (Theorem~\ref{thm:half-construction} and Corollary~\ref{cor:unequal}).

Table~\ref{tab:results} summarises the bounds proved below.

\begin{table}
\centering
\caption{Summary of results. For the first two rows and the last row the entries are the base $C$ of
a bound of the form $C^{\,n+o(n)}$; the remaining rows give the bounds themselves.}
\label{tab:results}
\small
\begin{tabular}{@{}llll@{}}
\hline
class of maximal antichains & lower bound & upper bound & see\\
\hline
all & $0.7071$ & $0.8$ & Thm.~\ref{thm:unrestricted}, \ref{thm:main-construction}\\
$|Y|\le n/2$ for all $Y$ & $0.7593$ & $0.8959$ & Thm.~\ref{thm:half}, Cor.~\ref{cor:unequal}\\
$|Y|\le K$ for all $Y$ & $\binom{K}{\lfloor K/2\rfloor}^{-1}$ & --- & Prop.~\ref{rem:sharper}\\
$|Y|\ge n-K$ for all $Y$ & $\binom{K}{\lfloor K/2\rfloor}^{-1}$ & --- & Cor.~\ref{cor:large}\\
$s\le|Y|\le n-s$ for all $Y$ & $\binom{n/2}{\max\{s,\lfloor n/4\rfloor\}}^{-1}$ & --- & Thm.~\ref{thm:band}\\
\hline
weakly saturated families & $0.7071$ & $0.7071$ & Thm.~\ref{thm:covering}\\
\hline
\end{tabular}
\end{table}

\subsection{Related work}

The classical Sperner's theorem is a theorem of Tur\'an type -- how large can a family be before it is forced to contain some forbidden structure.  The use of $L(\F)$ as a measure in other Tur\'an type problems within the Boolean lattice is not unique, see e.g. \cite{GLL12,GL15}.

Our problem here is really of `saturation' type -- that is, how small can a maximal family, with respect to avoiding some structure, be.  Historically, this is measured by the size of the family; see e.g. \cite{GKLPPP13,MNS14,FKKMRSS17,KLMPP21}.  Our work deals with the particular case of the two-element chain, and in this case the size of the family is a useless measure as $\{\emptyset\}$ is already a maximal antichain consisting of one set.  We are not aware of any prior work on this problem using the LYM weight.

For this problem, the only related work we are aware of, as mentioned above, deals with \emph{flat} antichains.  That is, antichains whose members have two consecutive sizes.  Gr\"uttm\"uller, Hartmann, Kalinowski, Leck and Roberts \cite{GHKLR09} treat
maximal antichains of $2$- and $3$-element sets; for the LYM weight the minimum tends to $\tfrac12$
\cite[Corollary~5]{GHKLR09}. Griggs, Hartmann, Kalinowski, Leck and Roberts \cite{GHKLR21} show that
for maximal squashed flat antichains on levels $k-1$ and $k$ the minimum tends to
$1-(k-1)^{k-1}/k^{k}$ \cite[Corollary~4.3]{GHKLR21}. See also \cite{GKLRS25,KLR13}. Flat maximal
antichains always have $L(\F)\ge1/n$ (Remark~\ref{rem:flat}), so the antichains of small weight that
we construct are not flat. Problem~2 of \cite{GHKLR21} asks for the minimum LYM weight of maximal
antichains with exactly two sizes that need not be consecutive, under an extra squashedness condition;
all our constructions have exactly two sizes, so without that condition this minimum is between
$(0.7071)^n$ and $(4/5)^n$.
\subsection{Organisation}

In Section~\ref{sec:prelim} we fix notation. Section~\ref{sec:lower} is about maximal antichains
without restrictions: the lower bound, the constructions, and weakly saturated families.
Section~\ref{sec:restricted} gives lower bounds when the sizes of the members are restricted,
Section~\ref{sec:below} gives constructions with all members of size at most $n/2$, and
Section~\ref{sec:open} collects open problems.

\subsection{Use of AI tools}\label{sec:methods}

All results in this paper were proved by the authors. A large language model (Claude,
Anthropic) was used to translate passages from Polish into English, to correct grammar
and mathematical wording, to check proofs and computations for errors, and to write
verification scripts. Ultimately, all mathematical content was verified by the authors,
who take full responsibility for it.

\section{Preliminaries}\label{sec:prelim}

For $0\le j\le n$ we write $\M_j=\binom{\bn}{j}$ for the $j$-th layer of the cube, so
$|\M_j|=\binom nj$, and we will call $\M_{n/2}$ the \emph{middle layer}. Members of a family $\F$ are denoted
$Y,Z$; arbitrary
subsets of $\bn$ are denoted $X$. For a family $\F$ we will put
\begin{align*}
  D(\F)&=\{X:\ X\subseteq Y\ \text{for some } Y\in\F\},\\
  U(\F)&=\{X:\ X\supseteq Y\ \text{for some } Y\in\F\},
\end{align*}
the down-set and the up-set generated by $\F$. In statements involving $n/2$, $n/4$ or $2n/5$ we
assume, for simplicity, that these are integers; replacing $n/2$, $n/4$, $2n/5$ by the nearest integers changes each binomial coefficient involved by at most a factor polynomial in $n$, so this doesn't affect any of the exponential rates (see also Remark~\ref{rem:divisibility}).

\begin{proposition}\label{prop:DU}
A family $\F\subseteq2^{\bn}$ is a maximal antichain if and only if $\F$ is an antichain and
$D(\F)\cup U(\F)=2^{\bn}$. In that case, we also have, $D(\F)\cap U(\F)=\F$.
\end{proposition}

\begin{proof}
By definition $\F$ is a maximal antichain precisely when it is an antichain and every $X\subseteq\bn$
is comparable with some member of $\F$; and $X$ is comparable with a member of $\F$ exactly when
$X\in D(\F)\cup U(\F)$.

For the second assertion, clearly $\F\subseteq D(\F)\cap U(\F)$. Conversely, if $X\in D(\F)\cap
U(\F)$ then $Y\subseteq X\subseteq Z$ for some $Y,Z\in\F$, so $Y\subseteq Z$; since $\F$ is an
antichain this forces $Y=Z$, hence $X=Y\in\F$.
\end{proof}
\begin{definition}\label{def:weak}
A family $\G\subseteq 2^{\bn}$ is \emph{weakly saturated} if every set
$X\subseteq\bn$ is comparable with some member of $\G$, that is, if
$D(\G)\cup U(\G)=2^{\bn}$.
\end{definition}

By Proposition~\ref{prop:DU}, a maximal antichain is exactly a weakly
saturated family that is also an antichain. A weakly saturated family need
not be an antichain: $\{\emptyset,[2]\}\subseteq 2^{[2]}$ is weakly
saturated, and for it $D(\G)\cap U(\G)=2^{[2]}\neq\G$, so the antichain
assumption in the second part of Proposition~\ref{prop:DU} cannot be
dropped.

Finally, let us mention an intuitive probabilistic interpretation of $L$. Although not strictly needed for what follows, it provides a very natural way to think about $L$. A \emph{maximal chain} is a chain
$\emptyset=X_0\subsetneq X_1\subsetneq\dots\subsetneq X_n=\bn$; there are $n!$ of them, one for each
ordering of $\bn$, and a uniformly random one passes through a fixed $X$ with probability
$|X|!\,(n-|X|)!/n!=\binom{n}{|X|}^{-1}$. Hence for any family $\F$,
\[
  L(\F)=\mathbb E\big[\,|\sigma\cap\F|\,\big],
\]
where $\sigma$ is a uniformly selected maximal chain, and if $\F$ is an antichain the intersection has
at most one element, so $L(\F)=\mathbb P[\sigma\cap\F\ne\emptyset]\le1$.
This is Lubell's proof of the LYM inequality.
\section{The unrestricted case}\label{sec:lower}

\subsection{The Lower Bound}

Before starting, we quickly recall a well-known binomial identity that we use in the proof.

\begin{lemma}\label{lem:binom}
For $0\le k\le j\le n$ and for $0\le j\le k\le n$ respectively,
\[
  \binom nk\binom{n-k}{j-k}=\binom nj\binom jk,
  \qquad
  \binom nk\binom kj=\binom nj\binom{n-j}{k-j}.
\]
\end{lemma}

Our main lower bound, then, is the following.

\begin{theorem}\label{thm:unrestricted}
Every maximal antichain $\F\subseteq2^{\bn}$ satisfies
\[
  L(\F)\ \ge\ \frac{1}{\binom{n/2}{n/4}}\ \approx\ \sqrt{\frac{\pi n}{4}}\;2^{-n/2}.
\]
\end{theorem}

\begin{proof}
Let $m=n/2$, so that $\M_m$ is the middle layer, and for $Y\in\F$ let
\[
  \N(Y)=\{X\in\M_m:\ Y\subseteq X\ \text{or}\ X\subseteq Y\}
\]
be the set of members of the middle layer comparable with $Y$.

Since $\F$ is a maximal antichain, every $X\in\M_m$ is
comparable with some $Y\in\F$, so $\M_m\subseteq\bigcup_{Y\in\F}\N(Y)$, and by the union bound
\begin{equation}\label{eq:cover}
  \binom nm=|\M_m|\le\sum_{Y\in\F}|\N(Y)|.
\end{equation}

Suppose $|Y|=k$. If $k\le m$, a set $X\in\M_m$ is comparable
with $Y$ only if $Y\subseteq X$, and such an $X$ is obtained by adding $m-k$ of the $n-k$
elements outside $Y$; so $|\N(Y)|=\binom{n-k}{m-k}$. If $k>m$, comparability means $X\subseteq Y$,
so $|\N(Y)|=\binom km$.

By Lemma~\ref{lem:binom} with $j=m$ (the first identity for $k\le m$, the
second for $k>m$),
\begin{equation}\label{eq:normal}
  \frac{|\N(Y)|}{\binom nm}=\frac{1}{\binom{n}{k}}\cdot
  \begin{cases}\binom mk, & k\le m,\\[1mm] \binom{n-m}{k-m}, & k>m.\end{cases}
\end{equation}

Since $m=n-m=n/2$, both numerators in \eqref{eq:normal} are
binomial coefficients from the same row $\binom{n/2}{\cdot}$ of Pascal's triangle. A binomial
coefficient is largest in the middle of its row, so both numerators are at most
$\binom{n/2}{n/4}$.

Finally,  dividing \eqref{eq:cover} by $\binom nm$ and using
\eqref{eq:normal}, we obtain
\[
  1\le\sum_{Y\in\F}\frac{|\N(Y)|}{\binom nm}
  \le\binom{n/2}{n/4}\sum_{Y\in\F}\frac{1}{\binom{n}{|Y|}}
  =\binom{n/2}{n/4}\,L(\F),
\]
which is the claimed bound. The asymptotic form follows from Stirling's formula,
$\binom{n/2}{n/4}\approx2^{n/2}/\sqrt{\pi n/4}$.
\end{proof}

Thus $L(\F)$ is at least $(1/\sqrt2)^{n}$ up to a polynomial factor, which is much better than the
trivial bound $2^{-n}$. Note that the proof used only that every set of the middle layer is
comparable with some member of $\F$, and never that $\F$ is an antichain. Hence
Theorem~\ref{thm:unrestricted} holds for every weakly saturated family; we come back to this in
Section~\ref{sec:weak}.

We remark that the proof of Theorem \ref{thm:unrestricted} can be phrased in a way that is similar to that of the classical probabilistic proof of the LYM inequality, as alluded to in Section \ref{sec:prelim}.

Indeed, consider a uniformly random maximal chain $\emptyset = X_0 \subsetneq X_1 \subsetneq \dots \subsetneq X_{n} = [n]$ and let $H$ be the event that the chain hits $\mathcal{F}$ (that is, the event that $X_i \in \mathcal{F}$ for some $i$.)  Then, as in the classical proof of the LYM inequality
\[
L(\mathcal{F}) = \p(H).
\]
The classical proof proceeds by noting that $\p(H) \leq 1$, however now we want to lower bound this quantity.  We do this by conditioning on $X_m$ where $m = \frac{n}{2}$-- the set where the chain hits the middle layer.  That is
\[
L(\mathcal{F}) = \p(H) = \sum_{X \in \binom{[n]}{m}} \p(H|X_{m} = X) \p(X_{m}=X) = \frac{1}{{n \choose n/2}} \sum_{X \in \binom{[n]}{m}} \p(H|X_{m} = X)
\]
But now, since $X$ is in $\mathcal{N}(Y)$ for some $Y$, we can lower bound \[\p(H|X_{m} = X) \geq \p(X_{|Y|} = Y| X_{m} = X) \geq \frac{1}{{n/2 \choose n/4}}.\]  Here the last inequality holds as conditioning on $X_m=X$ restricts the chain to live in the smaller subcube.  Summing over all ${n \choose n/2}$ different $X$ then yields the result.

While we choose to present the counting proof of Theorem~\ref{thm:unrestricted}, as we shall generalize it later, we wanted to highlight this connection to the well-known probabilistic proof of Sperner's theorem.

\subsection{Upper Bounds}\label{sec:unres-constr}

In this section we derive the main constructions providing upper bounds.  As a warm-up, we begin with a small construction of an antichain so that $L(\mathcal{F})$ tends to zero.

\begin{proposition}\label{prop:warmup}
For $n\ge3$ the family $\F_n=\big\{\{1\},\ \bn\setminus\{1\}\big\}$ is a maximal antichain with
$L(\F_n)=2/n$. In particular $L(\F_n)<1$ and $L(\F_n)\to0$.
\end{proposition}

\begin{proof}
That this is a maximal antichain is obvious; any set either contains $1$ or does not contain $1$ -- hence it is either a superset of $\{1\}$ or a subset of $[n]\setminus\{1\}$.  Furthermore,
\[
L(\mathcal{F}_n) = {n \choose 1}^{-1} + {n \choose n-1}^{-1} = \frac{2}{n}.
\]
\end{proof}

This already shows that Question~\ref{q:main} has answer $o(1)$, but the decay in this example is only polynomial. The
next construction is exponential.

\begin{theorem}\label{thm:main-construction}
Let $n=5m$ with $m\ge1$, let $\bn=A\sqcup B$ with $|A|=2m+1$ and $|B|=3m-1$, and put
\[
  \F_m=\binom{A}{m+1}\ \cup\ \Big\{ X^{c}: X \in \binom{A}{m+1}\Big\}.
\]
Then $\F_m$ is a maximal antichain,
\[
  L(\F_m)=\frac{2\binom{2m+1}{m+1}}{{n \choose m+1}},
  \qquad\text{and}\qquad
  L(\F_m)\sim\sqrt{\tfrac85}\Big(\tfrac45\Big)^{n}.
\]
\end{theorem}

\begin{proof}
Members of $\mathcal{F}_m$ are of two types: type I sets have $m+1$ elements, while type II sets have $4m-1$ elements.

\noindent\emph{$\F_m$ is an antichain:} Two distinct members of type I have the same size, as do two
distinct members of type II, so in both cases they are incomparable. Members of different
types are also incomparable.  Indeed, a type I set has $m+1$ elements from $A$, so cannot be contained in a type II set while type II sets are larger, so cannot be contained in a type I set.

\noindent\emph{$\F_m$ is maximal:}  Consider an arbitrary $X \subseteq\bn$.  If $|X \cap A| \leq m$, then it is contained in a type II set in $\mathcal{F}_m$.  Otherwise, $|X \cap A| \geq m+1$ and hence it contains a type I set in $\mathcal{F}_m$.  In either case, $X$ is comparable with a member of $\F_m$.

\noindent\emph{The weight:} Note that $\mathcal{F}_m$ is comprised of $\binom{2m+1}{m+1}$ members of type I, each of size $m+1$, and their complements.  These have the same weight, by symmetry of the binomial coefficient.  This yields the claimed weight, with the asymptotics following from Stirling's formula applied to each of the two binomial coefficients.
\end{proof}

This construction gives an upper bound of approximately $(4/5)^n$, while Theorem~\ref{thm:unrestricted} gives us a lower bound of the form
$\approx(0.7071)^n$.  The real minimum is somewhere between them.

\begin{remark}\label{rem:divisibility}
The hypothesis $5\mid n$ is for convenience only. For arbitrary $n$ take $m=\lfloor n/5\rfloor$ and
$|A|=2m+1$ and put the remaining elements into $B$; the proof of
Theorem~\ref{thm:main-construction} is unchanged and the exponential rate is unaffected.
\end{remark}

\subsection{Optimising the parameters of the construction}

Note that the example of Proposition \ref{prop:warmup} and Theorem~\ref{thm:main-construction} are both special cases of a more general construction.  Indeed, for any $0 \leq k \leq (n-2)/2$ one can construct a maximal antichain as follows: take all sets ${[2k+1] \choose k+1}$ and their complements.  The constructions then correspond to $k=0$ and $k=n/5$.

The choice of $m=n/5$ made above is, of course, not arbitrary. We will now show that it is essentially best possible
 \emph{within this family of constructions}.  Whether a better construction exists remains open.

\begin{proposition}\label{prop:optimal-ratio}
Let $n\ge2m+2$, and define $\F_m$ to be comprised of all sets of ${[2m+1] \choose m+1}$ and their complements. Then $\F_m$ is a maximal antichain with
\[
  L(\F_m)=\frac{2\binom{2m+1}{m+1}}{\binom{n}{m+1}}.
\]
If moreover $n\ge2m+4$, then
\[
  \frac{L(\F_{m+1})}{L(\F_m)}=\frac{4m+6}{n-m-1},
\]
and the ratio equals $1$ exactly when $n=5m+7$, that is, when $(2m+1)/n\to2/5$.
\end{proposition}

\begin{proof}
As observed in the proof of Theorem \ref{thm:main-construction} and above, $\F_m$ is a maximal antichain and has the claimed weight.

In the quotient $L(\F_{m+1})/L(\F_m)$, the factor $\binom{2m+3}{m+2}/\binom{2m+1}{m+1}$ equals
$2(2m+3)/(m+2)$ and the factor $\binom{n}{m+1}/\binom{n}{m+2}$ equals $(m+2)/(n-m-1)$; their product is
$(4m+6)/(n-m-1)$. This quotient is increasing in $m$, so $L(\F_m)$ decreases while the quotient is
below $1$ and increases once it is above $1$; the optimum is therefore where it crosses $1$, that is
$4m+6=n-m-1$.
\end{proof}

\begin{remark}
The optimal proportion can also be located using another method.
 Put $|A|=\alpha n$, so that the type I members have size $\approx\alpha
n/2$. Their number is $2^{\alpha n+o(n)}$, and
$\binom{n}{\alpha n/2}^{-1}=2^{-nH(\alpha/2)+o(n)}$, so the first term of $L$ has exponent
\[
  f(\alpha)=\alpha-H(\alpha/2),
\]
and by the complementation used in Proposition~\ref{prop:optimal-ratio} the second term has the same
exponent. Now $f'(\alpha)=1-\tfrac12\log_2\frac{2-\alpha}{\alpha}$, which is 0 when
$(2-\alpha)/\alpha=4 \Rightarrow \alpha=2/5$. Since $H(1/5)=\log_25-\tfrac85$, one finds
$f(2/5)=\tfrac25-\log_25+\tfrac85=\log_2\tfrac45$, so the optimal rate is exactly $4/5$, in agreement
with Theorem~\ref{thm:main-construction}.
\end{remark}

\begin{remark}
The family of maximal antichains in Theorem \ref{thm:main-construction} and Proposition \ref{prop:optimal-ratio} has appeared before, for instance in the work of Duffus, Sands and Winkler in \cite{DSW90} who were interested in, among other things, finding small subsets of $2^{[n]}$ intersecting all maximal antichains.  A similar optimization, finding the `best' parameter for this family, appears in that paper as well.
\end{remark}

\subsection{Weakly saturated families}\label{sec:weak}\label{sec:covering}

We now drop the antichain hypothesis. Let $\G\subseteq2^{\bn}$
be weakly saturated. Every maximal antichain is a weakly saturated family,
so the minimum of $L$ over weakly saturated families is at most the minimum over maximal antichains. It turns
out that for weakly saturated families the problem can be solved up to a polynomial factor.

\begin{theorem}\label{thm:covering}
Let $\mathcal{W}_n=\min\{L(\G):\ \G\subseteq2^{\bn}\ \text{a weakly saturated family}\}$. Then
\[
  \frac{1}{\binom{n/2}{n/4}}\;\le\;\mathcal{W}_n\;\le\;\frac{2\big(1+\ln\binom{n}{n/2}\big)}{\binom{n/2}{n/4}} .
\]
In particular $\mathcal{W}_n=\binom{n/2}{n/4}^{-1}$ up to a factor $O(n)$, and $\mathcal{W}_n=2^{-n/2+o(n)}$.
\end{theorem}

\begin{proof}
The lower bound is Theorem~\ref{thm:unrestricted}: by the remark after Theorem~\ref{thm:unrestricted} its proof uses only
that the middle layer is covered by the comparability neighbourhoods of $\G$, which is part of the
definition of a weakly saturated family.

For the upper bound, we first find $\C\subseteq\binom{\bn}{n/4}$ such that every $(n/2)$-element set
contains a member of $\C$. Regard each $(n/4)$-set $Y$ as covering the $(n/2)$-sets that contain it.
Each $(n/2)$-set contains exactly $\binom{n/2}{n/4}$ of the $(n/4)$-sets, so giving every $(n/4)$-set
the weight $\binom{n/2}{n/4}^{-1}$ is a fractional cover of total weight
$\binom{n}{n/4}/\binom{n/2}{n/4}$. Each $(n/4)$-set covers $\binom{3n/4}{n/4}\le\binom{n}{n/2}$ sets,
so by the theorem of Lov\'asz and Chv\'atal on the greedy algorithm for set cover
\cite{Lovasz,Chvatal}, the greedy algorithm produces $\C$ with
\[
  |\C|\;\le\;\Big(1+\ln\binom{n}{n/2}\Big)\cdot\frac{\binom{n}{n/4}}{\binom{n/2}{n/4}} .
\]
Put $\G=\C\cup\{\bn\setminus Y:\ Y\in\C\}$. Then $\G$ is a weakly saturated family: if $|X|\ge n/2$, choose an
$(n/2)$-subset $Z\subseteq X$ and then $Y\in\C$ with $Y\subseteq Z\subseteq X$; and if $|X|\le n/2$,
apply the same to $\bn\setminus X$ to obtain $Y\in\C$ with $Y\subseteq\bn\setminus X$, that is
$X\subseteq\bn\setminus Y\in\G$. The members of $\C$ have size $n/4$ and their complements size
$3n/4$, and $\binom{n}{n/4}=\binom{n}{3n/4}$, so
\[
  L(\G)=\frac{2|\C|}{\binom{n}{n/4}}\le\frac{2\big(1+\ln\binom{n}{n/2}\big)}{\binom{n/2}{n/4}} . \qedhere
\]
\end{proof}

The family $\G$ constructed above is far from being an antichain.  For each $Y\in\C$ the complement $\bn\setminus Y$
contains an $(n/2)$-set, which contains some $Y'\in\C$, and then $Y\subseteq\bn\setminus Y'\in\G$. Hence Theorem~\ref{thm:covering} does not settle Question~\ref{q:main}. This does, however, illustrate that the lower bound $2^{-n/2+o(n)}$ from Theorem \ref{thm:unrestricted} can only be improved by using the antichain hypothesis more strongly, since it is attained by weakly saturated families, up to a polynomial factor.

\section{Restricted lower bounds}\label{sec:restricted}

In the situation considered above, both the maximal antichains that were constructed and the ones that would arise if the lower bound, Theorem \ref{thm:unrestricted}, was tight would naturally lie split above and below the middle level.  This is unsurprising in a sense: small sets have many supersets, while large sets have many subsets so it is natural to construct maximal antichains that consist of both large and small sets.

If the sizes of sets in a maximal antichain are restricted one would naturally expect that the constructions would have much larger weight.  In this section and the next we provide both lower bounds and constructions that generalize the previous in this restricted setting.  In particular, we show that exponentially small weighted maximal antichains exist, even when all sets are restricted to lie on or below the middle level.

\subsection{Counting in an arbitrary layer}

We may repeat the count from Section~\ref{sec:lower} in any layer $\M_j$, while also specifying which
set sizes may occur in $\F$. We put $\binom rs=0$ when $s<0$ or $s>r$.

For $0\le j,k\le n$, put
\begin{equation}\label{eq:weight}
  w_j(k)=\begin{cases} \dbinom{j}{k}, & k\le j,\\[2.5mm] \dbinom{n-j}{k-j}, & k>j.\end{cases}
\end{equation}

\begin{lemma}\label{lem:master}
Suppose that every member of $\M_j$ is comparable with some member of $\F\subseteq2^{\bn}$. Then
\begin{equation}\label{eq:master}
  \sum_{Y\in\F}\frac{w_j(|Y|)}{\binom{n}{|Y|}}\ge1 .
\end{equation}
In particular, this holds for every $j$ when $\F$ is a maximal antichain.
\end{lemma}

\begin{proof}
Fix $Y\in\F$, and write $k=|Y|$. Let $N_j(Y)$ be the family of $j$-sets comparable with $Y$. Then
\[
  |N_j(Y)|=\begin{cases} \dbinom{n-k}{j-k}, & k\le j,\\[2.5mm] \dbinom{k}{j}, & k>j.\end{cases}
\]
Indeed, a comparable $j$-set contains $Y$ in the first case and is contained in $Y$ in the second.
Every $j$-set belongs to at least one of these neighbourhoods, so
\[
  \binom nj\le\sum_{Y\in\F}|N_j(Y)| .
\]
Divide by $\binom nj$ and apply Lemma~\ref{lem:binom} to each summand. The resulting inequality is
\eqref{eq:master}.
\end{proof}

\begin{corollary}\label{cor:master}
Let $\F\subseteq2^{\bn}$ be a maximal antichain, and let $S\subseteq\{0,\dots,n\}$ contain all sizes
occurring in $\F$. For every $j$,
\begin{equation}\label{eq:cormaster}
  L(\F)\ge\frac{1}{W_j(S)},\qquad W_j(S)=\max_{k\in S}w_j(k).
\end{equation}
\end{corollary}

\begin{proof}
By Lemma~\ref{lem:master},
\[
  1\le\sum_{Y\in\F}\frac{w_j(|Y|)}{\binom{n}{|Y|}}\le W_j(S)L(\F). \qedhere
\]
\end{proof}

The antichain property was not used in the counting argument. Thus \eqref{eq:master} and
\eqref{eq:cormaster} also hold for weakly saturated families.

\subsection{Small sets}

\begin{theorem}\label{thm:smallsets}
Suppose $4\mid n$ and $0\le K\le n/4$. If $\F\subseteq2^{\bn}$ is a maximal antichain and $|Y|\le K$
for every $Y\in\F$, then
\[
  L(\F)\ge\binom{n/2}{K}^{-1}.
\]
\end{theorem}

\begin{proof}
Take $j=n/2$ and $S=\{0,\dots,K\}$ in Corollary~\ref{cor:master}. For $k\in S$ we have
$w_{n/2}(k)=\binom{n/2}{k}$. These coefficients increase up to $k=n/4$, so their largest value on $S$
is $\binom{n/2}{K}$.
\end{proof}

\begin{remark}\label{rem:range}
The same argument works for $K\le n/2$, but when $K>n/4$ the largest coefficient is already in $S$.
For $4\mid n$ it gives
\[
  L(\F)\ge\binom{n/2}{\min\{K,n/4\}}^{-1}.
\]
In particular, if $K=\kappa n$ with $0<\kappa\le1/4$, then
\[
  L(\F)\ge2^{-(\frac12H(2\kappa)+o(1))n}.
\]
\end{remark}

\begin{proposition}\label{rem:sharper}
Let $0\le K\le n$, and let $\F\subseteq2^{\bn}$ be a maximal antichain whose members have size at most
$K$. Then
\begin{equation}\label{eq:layerK}
  L(\F)\ge\binom{K}{\lfloor K/2\rfloor}^{-1}.
\end{equation}
As $K\to\infty$, the right-hand side is asymptotic to $\sqrt{\pi K/2}\,2^{-K}$.
\end{proposition}

\begin{proof}
Count in layer $K$. All allowed sizes satisfy $k\le K$, so
\[
  W_K(\{0,\dots,K\})=\max_{0\le k\le K}\binom Kk=\binom{K}{\lfloor K/2\rfloor}.
\]
Apply Corollary~\ref{cor:master}. Stirling's formula gives the asymptotic expression.
\end{proof}

For $K=\kappa n$ with $0<\kappa\le1/4$, concavity of $H$ gives $\frac12H(2\kappa)\ge2\kappa>\kappa$; for
$1/4<\kappa<1/2$, the middle-layer bound has exponent $1/2>\kappa$. Thus counting in layer $K$ gives an
exponentially stronger bound for every fixed $0<\kappa<1/2$, and the two bounds agree at $K=n/2$.

\begin{remark}\label{rem:layerK}
If $K=o(n)$, optimising the layer in Corollary~\ref{cor:master} can improve \eqref{eq:layerK} by at
most a factor $2^{o(K)}$. Here is a short way to see this when $K\to\infty$. For $j\ge K$, taking
$k=\lfloor K/2\rfloor$ shows that $W_j\ge W_K$. For $j<K$, put $d=K-j$. Then
\[
  W_j\ge w_j(K)=\binom{n-j}{d}\ge\Big(\frac{n-K}{K}\Big)^{d}.
\]
A minimising layer has $W_j\le W_K\le2^K$, hence $d\le K/\log_2((n-K)/K)=o(K)$. At such a layer,
\[
  W_j\ge\binom{j}{\lfloor j/2\rfloor}\ge\frac{2^j}{j+1}=2^{K-o(K)}.
\]
If $K$ stays bounded, every $j<K$ is worse than $j=K$ once $n$ is large enough. For $K$ proportional to
$n$, a layer below $K$ can give a further exponential improvement; we shall do this for $K=n/2$ below.
\end{remark}

\begin{proposition}\label{rem:sharpK}
For $K=0$ or $K=1$, the minimum weight of a maximal antichain whose members have size at most $K$ is
$1$. For $K=2$ and $n\ge3$, it is
\begin{equation}\label{eq:K2}
  1-\frac{\lfloor n^2/4\rfloor}{n(n-1)}=\frac34+o(1).
\end{equation}
\end{proposition}

\begin{proof}
If $\emptyset\in\F$, then $\F=\{\emptyset\}$ and $L(\F)=1$. Otherwise a family with members of size at
most $1$ must contain every singleton, again giving weight $1$.

Now suppose the sizes are at most $2$, and $\emptyset\notin\F$. Let $S$ consist of the elements whose
singletons belong to $\F$, and put $T=\bn\setminus S$. No pair in $\F$ can meet $S$. Every pair inside
$T$ must belong to $\F$, since it is comparable with no other possible member. Also, $|T|\ne1$,
because a lone element of $T$ would have no comparable member of $\F$.

Conversely, the singletons from $S$ together with all pairs inside $T$ form a maximal antichain
whenever $|T|=0$ or $|T|\ge2$. Writing $t=|T|$, its weight is
\[
  \frac{n-t}{n}+\frac{t(t-1)}{n(n-1)}=1-\frac{t(n-t)}{n(n-1)}.
\]
For $n\ge3$, an allowed integer nearest to $n/2$ gives $t(n-t)=\lfloor n^2/4\rfloor$, proving
\eqref{eq:K2}.
\end{proof}

For $K=1$, \eqref{eq:layerK} is exact. For $K=2$, it gives $1/2$, whereas the minimum tends to $3/4$.

\subsection{Complements}

\begin{lemma}\label{lem:compl}
Put $\F^{*}=\{\bn\setminus Y:\ Y\in\F\}$. Then $\F^{*}$ is a maximal antichain if and only if $\F$ is,
and $L(\F^{*})=L(\F)$. A size $k$ occurs in $\F$ if and only if $n-k$ occurs in $\F^{*}$.
\end{lemma}

\begin{proof}
Taking complements reverses inclusion and preserves comparability. It therefore preserves both the
antichain property and maximality. The weights agree because $\binom nk=\binom{n}{n-k}$.
\end{proof}

\begin{corollary}\label{cor:large}
Let $\F\subseteq2^{\bn}$ be a maximal antichain, and suppose that $|Y|\ge n-K$ for every $Y\in\F$,
where $0\le K\le n$. Then
\[
  L(\F)\ge\binom{K}{\lfloor K/2\rfloor}^{-1}.
\]
If also $4\mid n$ and $K\le n/4$, then $L(\F)\ge\binom{n/2}{K}^{-1}$.
\end{corollary}

\begin{proof}
Every member of $\F^{*}$ has size at most $K$. Apply Proposition~\ref{rem:sharper}, and, for the
second bound, Theorem~\ref{thm:smallsets}. Lemma~\ref{lem:compl} gives the same bounds for $\F$.
\end{proof}

\subsection{Families in a band of layers}

\begin{theorem}\label{thm:band}
Let $n$ be even, and let $0\le s\le n/2$ be an integer. If $\F\subseteq2^{\bn}$ is a maximal antichain
with $s\le|Y|\le n-s$ for every $Y\in\F$, then
\[
  L(\F)\ge\binom{n/2}{\max\{s,\lfloor n/4\rfloor\}}^{-1}.
\]
\end{theorem}

\begin{proof}
Write $h=n/2$ and count in layer $h$. For $k\le h$, we have $w_h(k)=\binom hk$. For $k>h$, symmetry
gives
\[
  w_h(k)=\binom{h}{k-h}=\binom{h}{n-k}.
\]
As $k$ runs from $s$ to $n-s$, the indices $k$ and $n-k$ used here range over $s,\dots,h$. Hence
\[
  W_h=\max_{s\le r\le h}\binom hr=\binom{h}{\max\{s,\lfloor h/2\rfloor\}}.
\]
The formula includes $s=h$: there is then just one allowed index, and $W_h=1$. Now apply
Corollary~\ref{cor:master}.
\end{proof}

\begin{theorem}\label{thm:asym}
Let $0\le a\le b\le n$ be integers, and let $\F\subseteq2^{\bn}$ be a maximal antichain whose members
satisfy $a\le|Y|\le b$. Put
\[
  \mu=\max\{a,\lfloor b/2\rfloor\},\qquad \nu=\min\{b-a,\lfloor(n-a)/2\rfloor\}.
\]
Then
\[
  L(\F)\ge\binom b\mu^{-1}\qquad\text{and}\qquad L(\F)\ge\binom{n-a}{\nu}^{-1}.
\]
\end{theorem}

\begin{proof}
At $j=b$, only the first case of \eqref{eq:weight} occurs, and
\[
  W_b=\max_{a\le k\le b}\binom bk=\binom b\mu .
\]
At $j=a$, the formula $w_a(k)=\binom{n-a}{k-a}$ holds throughout $a\le k\le b$, including $k=a$. Thus
\[
  W_a=\max_{0\le r\le b-a}\binom{n-a}{r}=\binom{n-a}{\nu}.
\]
Use Corollary~\ref{cor:master} in each case.
\end{proof}

\begin{remark}\label{rem:flat}
If all members of a maximal antichain have size $k-1$ or $k$, with $1\le k\le n$, the first bound of
Theorem~\ref{thm:asym} gives
\[
  L(\F)\ge\binom{k}{k-1}^{-1}=\frac1k\ge\frac1n .
\]
In particular, flat maximal antichains cannot have exponentially small LYM weight.
\end{remark}

\subsection{Families of sets of size at most \texorpdfstring{$n/2$}{n/2}}\label{sec:half}

First suppose that $n$ is even. Let $h=n/2$, and take $S=\{0,\dots,h\}$. For $0\le j<h$, the largest
value of $w_j(k)$ with $k\le j$ is $\binom{j}{\lfloor j/2\rfloor}$. For $j<k\le h$, we have
$k-j\le h-j\le(n-j)/2$, so $\binom{n-j}{k-j}$ increases up to $k=h$. Consequently
\begin{equation}\label{eq:Wj}
  W_j=\max\Big\{\binom{j}{\lfloor j/2\rfloor},\binom{n-j}{h-j}\Big\},\qquad 0\le j\le h.
\end{equation}
At $j=h$, the second term is $1$, so the same formula still holds.

For $j=\lfloor\beta n\rfloor$, the two terms in \eqref{eq:Wj} have exponential orders
$2^{f_1(\beta)n+o(n)}$ and $2^{f_2(\beta)n+o(n)}$, where
\[
  f_1(\beta)=\beta,\qquad f_2(\beta)=(1-\beta)H\Big(\frac{1/2-\beta}{1-\beta}\Big).
\]
The first function increases and the second decreases on $(0,1/2)$. For example,
\[
  f_2'(\beta)=\log_2\frac{1/2-\beta}{1-\beta}<0 .
\]
Their endpoint values are $f_1(0)=0$, $f_2(0)=1$, $f_1(1/2)=1/2$, and $f_2(1/2)=0$. They therefore meet
at a unique point
\begin{equation}\label{eq:betastar}
  \beta^{*}=0.3972\ldots,\qquad \beta^{*}=(1-\beta^{*})H\Big(\frac{1/2-\beta^{*}}{1-\beta^{*}}\Big).
\end{equation}

\begin{theorem}\label{thm:half}
Let $\F\subseteq2^{\bn}$ be a maximal antichain whose members have size at most $n/2$. If $10\mid n$,
then
\begin{equation}\label{eq:half1}
  L(\F)\ge\binom{2n/5}{n/5}^{-1}\sim\sqrt{\frac{\pi n}{5}}\,2^{-2n/5}.
\end{equation}
More generally, as $n\to\infty$,
\begin{equation}\label{eq:half2}
  L(\F)\ge2^{-\beta^{*}n+o(n)}=(0.7593\ldots)^{n+o(n)}.
\end{equation}
\end{theorem}

\begin{proof}
First take $j=2n/5$ in \eqref{eq:Wj}. We must compare
\[
  \binom{2n/5}{n/5}\qquad\text{and}\qquad\binom{3n/5}{n/10}.
\]
Write $n=10t$ and set
\[
  r(t)=\frac{\binom{6t}{t}}{\binom{4t}{2t}} .
\]
Then $r(1)=1$, and cancellation of factorials gives
\[
  \frac{r(t+1)}{r(t)}=\frac{N(t)}{D(t)},
\]
where
\begin{align*}
  N(t)&=\prod_{i=1}^{6}(6t+i)\,\big((2t+1)(2t+2)\big)^{2},\\
  D(t)&=(t+1)\prod_{i=1}^{5}(5t+i)\prod_{i=1}^{4}(4t+i).
\end{align*}
Expanding the difference gives
\begin{align*}
  D(t)-N(t)&=144t+7768t^2+77096t^3+354400t^4\\
  &\quad+930720t^5+1510488t^6+1547304t^7\\
  &\quad+976880t^8+347776t^9+53504t^{10}>0\qquad(t\ge1).
\end{align*}
Thus $r(t)$ decreases from $1$, and $\binom{3n/5}{n/10}\le\binom{2n/5}{n/5}$.
Corollary~\ref{cor:master} now gives \eqref{eq:half1}; Stirling's formula gives its asymptotic form.

For \eqref{eq:half2}, take $j=\lfloor\beta^{*}n\rfloor$. By \eqref{eq:betastar}, both terms in
\eqref{eq:Wj} are $2^{\beta^{*}n+o(n)}$, so their maximum has the same exponential order. For odd $n$,
put $h=\lfloor n/2\rfloor$. The same formula for $W_j$ holds for $j\le h$, and changing $h$ by $1/2$
changes neither limiting exponent.
\end{proof}

The improvement over the unrestricted exponent in Section~\ref{sec:lower} is
$1/2-\beta^{*}=0.1027\ldots$.

\begin{proposition}\label{prop:barrier}
Put $W_j=\max_{0\le k\le n/2}w_j(k)$ and $\Lambda_n=\min_{0\le j\le n}W_j$. A lower bound obtained
solely by a nonnegative linear combination of \eqref{eq:master}, using nonnegativity of the level
weights, is at most
\[
  \frac{n+1}{\Lambda_n},\qquad \Lambda_n=2^{\beta^{*}n+o(n)}.
\]
Thus combining layers can improve the best single-layer bound by at most a factor $n+1$.
\end{proposition}

\begin{proof}
Write $\ell_k=|\F\cap\M_k|/\binom nk$. The inequalities available are
\[
  \sum_{k\le n/2}\ell_kw_j(k)\ge1,\qquad j=0,\dots,n.
\]
Multiplying these by $y_j\ge0$ and adding yields $L(\F)\ge\sum_jy_j$ whenever
\[
  \sum_{j=0}^{n}y_jw_j(k)\le1\qquad(0\le k\le n/2).
\]
For each $j$, choose $k$ attaining $W_j$. Nonnegativity gives $y_jW_j\le1$, hence
\[
  \sum_{j=0}^{n}y_j\le\sum_{j=0}^{n}\frac1{W_j}\le\frac{n+1}{\Lambda_n}.
\]
Put $h=\lfloor n/2\rfloor$. For $j\le h$, equation \eqref{eq:Wj} and the crossing in
\eqref{eq:betastar} give a minimum of exponential order $2^{\beta^{*}n+o(n)}$. For $j>h$, all allowed
$k$ lie below $j$, and
\[
  W_j=\binom{j}{\lfloor j/2\rfloor}\ge\binom{h}{\lfloor h/2\rfloor}=2^{n/2+o(n)}.
\]
These layers cannot lower the minimum.
\end{proof}

An improvement of the exponent must therefore use information beyond the inequalities in
Lemma~\ref{lem:master}.

\section{Constructions below the middle layer}\label{sec:below}\label{sec:upper}

In this section we investigate some generalizations of the constructions of Section~\ref{sec:lower}, constructing small maximal antichains of restricted sizes.

\subsection{Pairs and transversals}
As in Section~\ref{sec:lower} we begin by giving a warm-up example of an antichain whose weight goes to zero, this time ensuring that all members lie on or below the middle level.

\begin{proposition}\label{prop:transversals}
Let $n\ge4$ be even, and partition $\bn$ into pairs $P_i=\{2i-1,2i\}$, $1\le i\le n/2$. A transversal
contains exactly one element of each pair. The family
\[
  \F_n=\{P_1,\dots,P_{n/2}\}\cup\{T:\ T\ \text{is a transversal}\}
\]
is a maximal antichain. Its members have size $2$ or $n/2$, and
\begin{equation}\label{eq:transv}
  L(\F_n)=\frac{1}{n-1}+\frac{2^{n/2}}{\binom{n}{n/2}}\longrightarrow0 .
\end{equation}
\end{proposition}

\begin{proof}
Distinct pairs are incomparable, as are distinct transversals. A pair is not contained in a
transversal, because a transversal takes only one of its elements. Conversely, a transversal has at
least two elements and is not equal to a pair, so it cannot be contained in one.

To check maximality, take $X\subseteq\bn$. If it contains a pair, it contains a member of $\F_n$.
Otherwise it takes at most one element from each pair, and we can extend it to a transversal.

There are $n/2$ pairs and $2^{n/2}$ transversals. Their contributions are
\[
  \frac{n/2}{\binom n2}=\frac{1}{n-1},\qquad \frac{2^{n/2}}{\binom{n}{n/2}}\sim\sqrt{\frac{\pi n}{2}}\,2^{-n/2},
\]
which proves \eqref{eq:transv}.
\end{proof}

For $n=4$, this is the full middle layer, so $L(\F_4)=1$. For even $n\ge6$, both terms in
\eqref{eq:transv} decrease with $n$, and their sum is $3/5$ at $n=6$; hence $L(\F_n)<1$. For odd
$n\ge5$, apply the construction on $[n-1]$ and add the singleton $\{n\}$. Sets containing $n$ are
comparable with that singleton, and all other sets are handled on $[n-1]$. The resulting antichain is
maximal, its members still have size at most $n/2$, and its weight tends to zero: passing from $n-1$ to
$n$ does not increase the contribution of any old member, and adds just $1/n$.

\subsection{A family with a size parameter}

The next construction gives exponentially small weight when its parameter grows with $n$.

\begin{theorem}\label{thm:Tfree}
Let $n$ be even, and write $\bn=P\sqcup Q$, where $|P|=|Q|=n/2$. Choose an integer $a\ge0$ with
$a+1<n/2$, and put
\[
  \T=\binom{P}{a+1},\qquad \B=\Big\{X\in\binom{\bn}{n/2}:\ |X\cap P|\le a\Big\}.
\]
Then $\F_{n,a}=\T\cup\B$ is a maximal antichain with all member sizes at most $n/2$, and
\begin{equation}\label{eq:Tfree}
  L(\F_{n,a})=\frac{\binom{n/2}{a+1}}{\binom{n}{a+1}}+\frac{\sum_{i=0}^{a}\binom{n/2}{i}^{2}}{\binom{n}{n/2}} .
\end{equation}
For fixed $a$, $\lim_{n\to\infty}L(\F_{n,a})=2^{-(a+1)}$.
\end{theorem}

\begin{proof}
Within each of $\T$ and $\B$, the sets have equal size. A member of $\B$ contains at most $a$ points of
$P$, so it cannot contain an $(a+1)$-subset of $P$. It cannot be contained in such a subset either,
since its size is larger. Thus $\F_{n,a}$ is an antichain.

Let $X\subseteq\bn$. If $|X\cap P|\ge a+1$, then $X$ contains a member of $\T$. Suppose instead that
$|X\cap P|\le a$. If $|X|\le n/2$, extend $X$ to size $n/2$ using points of $Q$. There are enough,
because
\[
  |Q\setminus X|=n/2-|X\cap Q|\ge n/2-|X| .
\]
The extension belongs to $\B$. If $|X|>n/2$, any $n/2$-subset of $X$ belongs to $\B$ instead. Every
$X$ is therefore comparable with a member of $\F_{n,a}$.

There are $\binom{n/2}{a+1}$ members of $\T$. A set in $\B$ with $i$ points in $P$ has $n/2-i$ points
in $Q$, so
\[
  |\B|=\sum_{i=0}^{a}\binom{n/2}{i}\binom{n/2}{n/2-i}=\sum_{i=0}^{a}\binom{n/2}{i}^{2}.
\]
This proves \eqref{eq:Tfree}.

For fixed $a$, the numerator of the second term has polynomial growth, while its denominator has
exponential growth; this term tends to zero. Writing $n=2h$, the first term is
\[
  \frac{\binom{h}{a+1}}{\binom{2h}{a+1}}=\prod_{r=0}^{a}\frac{h-r}{2h-r}\longrightarrow\Big(\frac12\Big)^{a+1}. \qedhere
\]
\end{proof}

We use the usual entropy estimate \cite[Chapter~11]{CoverThomas}:
\begin{equation}\label{eq:entropy}
  \frac{2^{NH(k/N)}}{N+1}\le\binom Nk\le2^{NH(k/N)},\qquad 0\le k\le N.
\end{equation}

\begin{theorem}\label{thm:half-construction}
Let $\varepsilon^{*}=0.1370\ldots$ be the unique solution in $(0,1/4)$ of
\[
  H(\varepsilon)+\tfrac12H(2\varepsilon)=1,
\]
and put
\[
  c^{*}=1-H(2\varepsilon^{*})=0.1527\ldots .
\]
For even $n\ge4$ and $a=\lfloor\varepsilon^{*}n\rfloor$, the family in Theorem~\ref{thm:Tfree}
satisfies
\[
  L(\F_{n,a})=2^{-(c^{*}+o(1))n}=(0.8995\ldots)^{n+o(n)} .
\]
\end{theorem}

\begin{proof}
Fix $0<\varepsilon<1/4$, set $a=\lfloor\varepsilon n\rfloor$, and write the two terms of
\eqref{eq:Tfree} as $T_1$ and $T_2$. Equation \eqref{eq:entropy}, applied to the numerator and
denominator, gives
\[
  \frac1n\log_2T_1=\frac12H\Big(\frac{2(a+1)}{n}\Big)-H\Big(\frac{a+1}{n}\Big)+o(1)=g_1(\varepsilon)+o(1),
\]
where $g_1(\varepsilon)=\frac12H(2\varepsilon)-H(\varepsilon)$. Since $a<n/4$, the largest summand in
$T_2$ occurs at $i=a$, and
\[
  \frac{\binom{n/2}{a}^{2}}{\binom{n}{n/2}}\le T_2\le(a+1)\frac{\binom{n/2}{a}^{2}}{\binom{n}{n/2}} .
\]
Using \eqref{eq:entropy} again yields
\[
  \frac1n\log_2T_2=H(2\varepsilon)-1+o(1)=g_2(\varepsilon)+o(1).
\]
It follows that
\[
  \frac1n\log_2L(\F_{n,a})=\max\{g_1(\varepsilon),g_2(\varepsilon)\}+o(1).
\]
On $(0,1/4)$,
\[
  g_1'(\varepsilon)=\log_2\frac{1-2\varepsilon}{2(1-\varepsilon)}<0,\qquad g_2'(\varepsilon)=2H'(2\varepsilon)>0.
\]
At the left endpoint, $g_1$ tends to $0$ and $g_2$ to $-1$. At the right endpoint,
$g_1(1/4)=1/2-H(1/4)<0=g_2(1/4)$. Their maximum is therefore smallest where they agree. The equation
$g_1(\varepsilon)=g_2(\varepsilon)$ is precisely $H(\varepsilon)+\frac12H(2\varepsilon)=1$. At its
unique solution, the common value is $-c^{*}$, proving the claim.
\end{proof}

Together with Theorem~\ref{thm:half}, this places the minimum weight under the size restriction
between $(0.7593\ldots)^{n+o(n)}$ and $(0.8995\ldots)^{n+o(n)}$ (improved in Corollary~\ref{cor:unequal} below).

\subsection{Unequal parts}

\begin{proposition}\label{prop:unequal}
Write $h=\lfloor n/2\rfloor$, and partition $\bn=P\sqcup Q$ with $|P|=p$ and $|Q|=q$. Suppose
\[
  0\le a<p,\qquad a+1<h,\qquad q+a\ge h.
\]
Then
\[
  \F(P,Q,a)=\binom{P}{a+1}\cup\Big\{X\in\binom{\bn}{h}:\ |X\cap P|\le a\Big\}
\]
is a maximal antichain, and
\begin{equation}\label{eq:unequal}
  L(\F(P,Q,a))=\frac{\binom{p}{a+1}}{\binom{n}{a+1}}+\frac{\sum_{i=0}^{a}\binom pi\binom{q}{h-i}}{\binom nh} .
\end{equation}
\end{proposition}

\begin{proof}
The antichain argument is unchanged: a set in the middle layer has at most $a$ points in $P$, so it
cannot contain a member of $\binom{P}{a+1}$.

For maximality, let $X\subseteq\bn$. If $|X\cap P|\ge a+1$, it contains a member of $\binom{P}{a+1}$.
Otherwise, if $|X|\le h$, extend $X$ without allowing its $P$-part to exceed $a$. Such an extension can
have size $q+a\ge h$, so it can be stopped at size $h$. If $|X|>h$, any $h$-subset of $X$ has at most
$a$ points in $P$. In both cases we obtain a comparable member of the family. Finally, choosing $i$
points from $P$ and $h-i$ from $Q$ gives the sum in \eqref{eq:unequal}.
\end{proof}

\begin{corollary}\label{cor:unequal}
For $80\mid n$, take
\[
  p=\frac{3n}{5},\qquad q=\frac{2n}{5},\qquad a=\frac{3n}{16}.
\]
Then the family in Proposition~\ref{prop:unequal} has weight
\[
  L(\F(P,Q,a))=(0.8959\ldots)^{n+o(n)} .
\]
For arbitrary $n$ families exist of the same exponential weight.
\end{corollary}

\begin{proof}
The hypotheses hold, since $q+a=47n/80\ge n/2$. Let $U_1$ and $U_2$ denote the two terms in
\eqref{eq:unequal}. The entropy estimate gives
\[
  \frac1n\log_2U_1=\frac35H\Big(\frac5{16}\Big)-H\Big(\frac3{16}\Big)+o(1)=-0.1585\ldots+o(1).
\]
For $b_i=\binom pi\binom{q}{h-i}$, successive nonzero terms satisfy
\[
  \frac{b_{i+1}}{b_i}=\frac{(p-i)(h-i)}{(i+1)(q-h+i+1)} .
\]
For the chosen parameters this ratio is greater than $1$ whenever $i<a$. Thus
$b_a\le\sum_{i=0}^{a}b_i\le(a+1)b_a$, and
\[
  \frac1n\log_2U_2=\frac35H\Big(\frac5{16}\Big)+\frac25H\Big(\frac{25}{32}\Big)-1+o(1)=-0.1592\ldots+o(1).
\]
The first exponent is larger, so it is the exponent of $U_1+U_2$. Exponentiating gives the stated
rate.

For arbitrary $n$, put $h=\lfloor n/2\rfloor$, round $p$ and $a$ to integers, and put $q=n-p$. The
strict margins in the hypotheses remain valid for all sufficiently large $n$, and the changes in the
logarithms of the binomial coefficients are $O(\log n)$. Since $h/n\to1/2$, the two limiting exponents
are unchanged.
\end{proof}

\section{Open problems}\label{sec:open}

Write $\mathcal{L}_n$ for the minimum of $L(\F)$ over maximal antichains in $2^{\bn}$.

\begin{enumerate}
\item Section~\ref{sec:lower} gives
\[
  2^{-n/2+o(n)}\le \mathcal{L}_n\le(4/5)^{n+o(n)} .
\]
For weakly saturated families, the minimum already has exponential rate $1/\sqrt2$. Is a larger rate
forced by the antichain condition, or can maximal antichains also attain $2^{-n/2+o(n)}$? Any
improvement of the lower exponential rate must use the antichain condition. One possible approach is
to estimate how much the comparability neighbourhoods are forced to overlap. Exact minima for small $n$
might help distinguish the possible rates.

\item Does $\lim_{n\to\infty}\mathcal{L}_n^{1/n}$ exist? It would suffice to combine maximal antichains on
disjoint ground sets in such a way that the weight of the resulting maximal antichain is at most the
product of the original weights. This would make $\mathcal{L}_n$ submultiplicative, and Fekete's lemma would
apply to $\log \mathcal{L}_n$.

\item For fixed $K\ge3$, determine the minimum weight of a maximal antichain all of whose members have
size at most $K$, at least asymptotically as $n\to\infty$. Proposition~\ref{rem:sharpK} gives the
answer for $K\le2$. If the allowed sizes are exactly $2$ and $3$, the minimum tends to $1/2$
\cite[Corollary~5]{GHKLR09}. How does the minimum for all sizes up to $K$ behave as $K$ grows?

\item Let $r_n$ be the minimum weight of a maximal antichain whose members have size at most $n/2$.
Theorem~\ref{thm:half} and Corollary~\ref{cor:unequal} give
\[
  (0.7593\ldots)^{n+o(n)}\le r_n\le(0.8959\ldots)^{n+o(n)} .
\]
What is the correct exponential order? Proposition~\ref{prop:barrier} shows that a stronger lower
exponent cannot come solely from combining the inequalities of Lemma~\ref{lem:master}.
\end{enumerate}

\backmatter

\bmhead{Acknowledgements}
This work began as a research project at the 2026 Yau Mathcamp, where it received an honorable
mention; we thank the organisers of the camp.

\section*{Statements and Declarations}

\begin{itemize}
\item \textbf{Funding.} P.~Horn's research is partially supported by the Simons Foundation under Travel Support for Mathematicians gift number SFI-MPS-TSM-00025233. The other authors did not receive support from any organisation for the submitted work.
\item \textbf{Competing interests.} The authors have no competing interests to declare that are
relevant to the content of this article.
\item \textbf{Data availability.} No datasets were generated or analysed in this study.
\item \textbf{Code availability.} The verification scripts are available from the authors on reasonable request.
\item \textbf{Author contributions.} All authors contributed to the research and to the writing of
the manuscript, and all authors read and approved the final manuscript.
\end{itemize}

\end{document}